\documentclass[preprint,10pt,a4paper,lefttitle,numbers,nopreprintline]{elsarticle}
\biboptions{sort&compress}

\journal{Journal of Combinatorial Theory, Series B}
\usepackage{amsmath,amssymb,amsthm,mathtools,color,mathrsfs,booktabs,tabularx}
\usepackage{lmodern,microtype}
\usepackage[a4paper,textwidth=386bp,top=25mm,bottom=25mm,footskip=12mm]{geometry}
\usepackage{caption}
\usepackage{enumitem}
\newif\ifshowrevisions
\showrevisionstrue
\ifshowrevisions
  \usepackage[normalem]{ulem}
  \definecolor{revisionblue}{rgb}{0,0.16,0.72}

  \newcommand{\oldpassage}[1]{\par\begingroup\small\noindent\color{black}\setlength{\ULdepth}{3.85pt}\renewcommand{\ULthickness}{.35pt}\rightskip=0pt plus 5em\emergencystretch=3em\relax #1\par\endgroup\nobreak\noindent\ignorespaces}
  \newcommand{\revised}[1]{{\color{revisionblue}#1}}
  
\else
  \newcommand{\oldpassage}[1]{\ignorespaces}
  \newcommand{\revised}[1]{#1}
  
\fi
\usepackage{needspace}
\usepackage[hidelinks,hyperfootnotes=false]{hyperref}
\hypersetup{
  pdftitle={Complete tripartite factors in graphs with small independence number},
  pdfauthor={Jinze Hu, Zhen Liu, Menghan Ma},
  pdfkeywords={Graph tilings, Ramsey--Tur\'an theory, Minimum degree, Independence number}
}
\usepackage[nameinlink,capitalize]{cleveref}

\newtheorem{theorem}{Theorem}[section]
\newtheorem{lemma}[theorem]{Lemma}

\newtheorem{proposition}[theorem]{Proposition}
\newtheorem{corollary}[theorem]{Corollary}
\newtheorem{claim}{Claim}[theorem]

\newtheorem{conjecture}[theorem]{Conjecture}
\theoremstyle{definition}
\newtheorem{definition}[theorem]{Definition}
\theoremstyle{remark}

\newcommand{\ar}{\operatorname{ar}}
\newcommand{\arcr}{\operatorname{ar}_{\mathrm{cr}}}
\newcommand{\AP}{\operatorname{AP}}
\newcommand{\hcf}{\operatorname{hcf}}

\newcommand{\e}{\mathbf{e}}
\newcommand{\Tcal}{\mathcal{T}}
\newcommand{\Pcal}{\mathcal{P}}

\begin{document}
\thispagestyle{plain}
\begingroup
\linespread{1}\selectfont
\renewcommand{\thefootnote}{\fnsymbol{footnote}}

\begin{center}
  {\LARGE Complete tripartite factors in graphs with small independence number\footnotemark[1]\par}
  \vspace{1.5em}
  {\large Jinze Hu, Zhen Liu\footnotemark[2], Menghan Ma\par}
  \vspace{1mm}
  {\normalsize\itshape Center for Discrete Mathematics, Fuzhou University, Fuzhou, Fujian, 350108 China\par}
\end{center}
\footnotetext[1]{E-mail addresses: \href{mailto:hujinze@fzu.edu.cn}{hujinze@fzu.edu.cn} (J. Hu); \href{mailto:1552580575@qq.com}{1552580575@qq.com} (Z. Liu); \href{mailto:menghanma664@163.com}{menghanma664@163.com} (M. Ma).}
\footnotetext[2]{Corresponding author.}

\vspace{1.5em}
\begin{center}
  \textbf{\abstractname}
\end{center}
{\small\noindent
Let $H=K_{r,s,t}$, where $3\le r\le s\le t$, and put $h=r+s+t$.
We prove that for every $\varepsilon>0$ there is an $\alpha>0$ such that every sufficiently large graph $G$ of order $n$ divisible by $h$ has an $H$-factor provided that $\alpha(G)\le\alpha n$ and $\delta(G)\ge\bigl(\frac12+\frac{r-2}{2h}+\varepsilon\bigr)n$.
This sharp bound confirms the conjecture of Chen, Han, Wang and Yang for $r\ge3$. Together with the known case $r\le2$, it settles the problem for all complete tripartite graphs.
\par}

\medskip
{\small
\par}

\endgroup

\section{Introduction}
For a fixed graph $H$, an \emph{$H$-tiling} in a graph $G$ is a family of vertex-disjoint copies of $H$. It is an \emph{$H$-factor} if it covers all vertices of $G$. We write $\alpha(G)$ for the maximum size of an independent set in $G$ and $\delta(G)$ for its minimum degree.
Kirkpatrick and Hell~\cite{HellKirkpatrick1983} showed that deciding whether a graph contains an $H$-factor is NP-complete whenever $H$ has a component on at least three vertices.
This motivates the search for sufficient degree conditions.

Dirac~\cite{Dirac1952} proved that every graph of order $n\ge3$ and minimum degree at least $n/2$ has a Hamilton cycle.
For even $n$, alternate edges of such a cycle form a perfect matching.
Corr\'adi and Hajnal~\cite{CorradiHajnal1963} proved that $\delta(G)\ge 2n/3$ guarantees a triangle-factor when $3\mid n$.
Hajnal and Szemer\'edi~\cite{HajnalSzemeredi1970} extended this to every $r\ge2$, that is, if $r\mid n$ and $\delta(G)\ge(1-1/r)n$, then $G$ has a $K_r$-factor
and the bound is sharp.
Indeed, moving one vertex between two parts of the Tur\'an graph $T_r(n)$~\cite{Turan1941} lowers the minimum degree by one and creates a part of size $n/r+1$, which $n/r$ disjoint $r$-cliques cannot cover.
For a general graph $H$ on $h$ vertices, Alon and Yuster~\cite{AlonYuster1996} proved that $\delta(G)\ge(1-1/\chi(H)+\varepsilon)n$ suffices for an $H$-factor whenever $n$ is sufficiently large and divisible by $h$.
Subsequent work~\cite{Komlos2000,KomlosSarkozySzemeredi2001} led to the threshold of K\"uhn and Osthus~\cite{KuhnOsthus2009}, determined up to an additive constant depending on $H$.
Their proof uses the blow-up lemma of Koml\'os, S\'ark\"ozy and Szemer\'edi~\cite{KomlosSarkozySzemeredi1997} to find $H$-factors in superregular multipartite graphs.
See also the survey~\cite{KuhnOsthus2009'}.

The extremal example above has an independent set of linear order.
Balogh, Molla and Sharifzadeh~\cite{BaloghMollaSharifzadeh2016} studied how the threshold changes when $\alpha(G)=o(n)$ and settled the case of triangle-factors.
For $r\ge4$, Knierim and Su~\cite{KnierimSu2021} obtained the following bound.

\begin{theorem}[\cite{KnierimSu2021}]\label{thm1}
  For every integer $r\ge4$ and every $\gamma>0$, there is an $\alpha>0$ such that the following holds for all sufficiently large $n$.
  Let $G$ be an $n$-vertex graph with $r\mid n$, $\delta(G)\ge (1-2/r+\gamma)n$ and $\alpha(G)\le \alpha n$.
  Then $G$ contains a $K_r$-factor.
\end{theorem}

Building on earlier work on Ramsey--Tur\'an problems and tilings~\cite{HanMorrisWangYang2024,KnierimSu2021,NenadovPehova2020}, Chen, Han, Wang and Yang~\mbox{\cite{ChenHanWangYang2024}} studied this problem and proposed a conjecture describing the minimum degree threshold for $H$-factors in graphs with small independence number.  Before recalling the conjecture, we introduce some notation.

\begin{definition}
	An \textit{acyclic partition} of a graph $H$ is a partition of its vertex set into classes each inducing a forest.
	The minimum number of classes is its \textit{vertex arboricity}, denoted by $\operatorname{ar}(H)$.
	An acyclic partition with exactly $\ar(H)$ classes is called \textit{optimal}.
\end{definition}

In Ramsey--Tur\'an theory, Erd\H{o}s, Hajnal, S\'os and Szemer\'edi~\cite{ErdosHajnalSosSzemeredi1983} used the vertex arboricity of $H$ to bound the number of edges in an $H$-free graph with sublinear independence number.
Chen, Han, Wang and Yang~\cite{ChenHanWangYang2024} extended the clique-factor bound to general graphs using optimal acyclic partitions.

Set $f(H)=2\ar(H)-1$ if some optimal acyclic partition has an independent class and every other class has twice its size. Otherwise, set $f(H)=2\ar(H)$.

\begin{theorem}[\cite{ChenHanWangYang2024}]\label{thm2}
Let $H$ be a graph on $h\ge3$ vertices.
For every $\gamma>0$, there exists $\alpha>0$ such that for any sufficiently large $n$ with $h\mid n$, every $n$-vertex graph $G$ satisfying $\delta(G)\ge\max\{(1-\frac{2}{f(H)}+\gamma)n,(\frac12+\gamma)n\}$ and $\alpha(G)\leq \alpha n$ contains an $H$-factor.
\end{theorem}

The lower bounds of~\cite{ChenHanWangYang2024} use the class sizes in optimal acyclic partitions and the orders of the components of $H$.

\begin{definition}
Let $\ell=\ar(H)$ and let $\AP$ be the family of optimal acyclic partitions of $H$.
For each $\mathcal P\in\AP$, write $x_1\le\cdots\le x_\ell$ for its class sizes.
Define $\hcf_1(H,\AP)$ to be the greatest common divisor of the differences $x_{i+1}-x_i$ over all $\mathcal P\in\AP$ and $1\le i<\ell$, with the convention that $\hcf_1(H,\AP)=\infty$ when $\ell=1$.
Let $\hcf_2(H,\AP)$ denote the greatest common divisor of the orders of the components of $H$.

	For $\ell=1$, we write $\hcf(H,\AP)=1$ if $\hcf_2(H,\AP)=1$.
	For $\ell=2$, we write $\hcf(H,\AP)=1$ if both $\hcf_2(H,\AP)=1$ and $\hcf_1(H,\AP)\le2$.
	For $\ell\ge3$, we write $\hcf(H,\AP)=1$ if $\hcf_1(H,\AP)=1$.
\end{definition}

\begin{definition}
Let $H$ be an $h$-vertex graph.
Write $\sigma(H)$ for the smallest size of a class in any optimal acyclic partition of $H$.
The \emph{critical arboricity} of $H$ is $\arcr(H)=(\ar(H)-1)h/(h-\sigma(H))$.
\end{definition}

\begin{proposition}[\cite{ChenHanWangYang2024}]
Let $\alpha>0$ and let $H$ be an $h$-vertex graph.
\begin{enumerate}[label=(\roman*),ref={\thetheorem(\roman*)}]
  \item\label{prop-divisibility-lower}
  If $\hcf(H,\AP)\ne 1$, then for all sufficiently large $n$, there exists an $n$-vertex graph $G$ with $\alpha(G)\le\alpha n$ and $\delta(G)\ge\max\{(1-1/\ar(H))n-2,\,n/2-2\}$ such that $G$ has no $H$-factor.

 \item\label{prop-critical-arboricity-lower}
  For all sufficiently large $n$ with $h\mid n$, there exists an $n$-vertex graph $G$ with $\alpha(G)\le\alpha n$ and $\delta(G)\ge(1-1/\arcr(H))n-1$ such that $G$ has no $H$-factor.
\end{enumerate}
\end{proposition}

For $\ar(H)\ge2$, the construction in the proof of Proposition~\ref{prop-critical-arboricity-lower} starts with a complete $\ar(H)$-partite graph with one part $V_1$ of size $\sigma(H)n/h-1$.
Using a result of Erd\H{o}s~\cite{Erdos1959}, Chen, Han, Wang and Yang place a graph of girth greater than $h$ and independence number at most $\alpha n$ inside each part.
The parts therefore give an optimal acyclic partition of each copy of $H$.
Each copy uses at least $\sigma(H)$ vertices of $V_1$, so $n/h$ disjoint copies would require one more vertex than $V_1$ contains.

For $\ar(H)\ge3$ and $\hcf(H,\AP)=1$, Chen, Han, Wang and Yang conjectured that the bound in Proposition~\ref{prop-critical-arboricity-lower} is asymptotically sharp.

\begin{conjecture}[\cite{ChenHanWangYang2024}]
	\label{conj:CHWY}
Let $H$ be an $h$-vertex graph with $\ar(H)\ge3$ and $\hcf(H,\AP)=1$.
For every $\varepsilon>0$, there is an $\alpha>0$ such that, for all sufficiently large $n$ divisible by $h$, every $n$-vertex graph $G$ with $\alpha(G)\le\alpha n$ and $\delta(G)\ge\bigl(\max\{1-1/\arcr(H),\,1/2\}+\varepsilon\bigr)n$
contains an $H$-factor.
\end{conjecture}

Unless stated otherwise, let $H=K_{r,s,t}$ with parts $A,B,C$ of sizes $3\le r\le s\le t$, respectively, and put $h=r+s+t$.
The three parts give $\ar(H)\le3$. If $H[U]$ is a forest for $U\subseteq V(H)$, then at most one part contains two or more vertices of $U$.
Thus $H-U$ contains a $4$-cycle. This proves $\ar(H)=3$.

Moving one vertex from $A$ to $C$ gives another optimal acyclic partition, since the enlarged class induces a star.
The gaps between the two smallest classes in these partitions are $s-r$ and $s-r+1$, so $\hcf(H,\AP)=1$.
Moving two distinct vertices of $A$, one to $B$ and one to $C$, gives two stars and an independent set of size $r-2$. Hence $\sigma(H)\le r-2$.
Conversely, removing a class of size at most $r-3$ would leave a complete tripartite graph with all parts of size at least three. By the preceding argument, it cannot be partitioned into two induced forests.
Thus $\sigma(H)=r-2$. Let
\[
  \delta_{r,s,t}=1-\frac{1}{\arcr(H)}=\frac12+\frac{r-2}{2h}.
\]
Our main result verifies Conjecture~\ref{conj:CHWY} for this family.

\begin{theorem}\label{main-thm}
For every $\gamma>0$, there exists $\alpha>0$ such that for all sufficiently large $n$ divisible by $h$, every $n$-vertex graph $G$ satisfying $\delta(G)\ge(\delta_{r,s,t}+\gamma)n$ and $\alpha(G)\le\alpha n$ contains an $H$-factor.
\end{theorem}

\begin{corollary}\label{cor-all-tripartite}
	For integers $1\le r\le s\le t$, let $h=r+s+t$. The asymptotically sharp minimum-degree coefficient guaranteeing a $K_{r,s,t}$-factor in an $n$-vertex graph $G$ with $h\mid n$ and $\alpha(G)=o(n)$ is
	$\frac12+\frac{\max\{r-2,0\}}{2h}$.
\end{corollary}

\begin{proof}
For $r\ge3$, the result follows from Theorem~\ref{main-thm} and Proposition~\ref{prop-critical-arboricity-lower}.
For $r\le2$, move one vertex from the first part to the second and, if $r=2$, the other to the third.
Both classes induce forests, and $H$ contains a triangle, so $\ar(H)=2$. Thus $f(H)\le4$, and Theorem~\ref{thm2} gives the upper bound $1/2$.
Since $H$ is connected, $\hcf_2(H,\AP)=h>1$. Thus $\ar(H)=2$ implies $\hcf(H,\AP)\ne1$, and Proposition~\ref{prop-divisibility-lower} gives the matching lower bound.
\end{proof}

The rest of the paper is organized as follows. Section~\ref{sec-regularity} recalls the regularity lemma and shows how to embed copies of $H$ across three clusters. In Section~\ref{sec-almost}, we find an $H$-tiling that covers almost all vertices. In Section~\ref{sec-absorption}, we combine this result with an absorbing set to prove Theorem~\ref{main-thm}.

For $v\in V(G)$ and $U\subseteq V(G)$, write $N_G(v)$ for its neighborhood, $d_G(v)=|N_G(v)|$, and $N_G(v;U)=N_G(v)\cap U$.
We omit the subscript when the graph is clear.
Let $G[U]$ denote the subgraph induced by $U$.
We write $[\ell]=\{1,\ldots,\ell\}$.
The \emph{profile} of an ordered acyclic partition of $H$ is the triple of its class sizes.
We use the three acyclic partitions with profiles $P$, $S$ and $D$ listed in Table~\ref{tab-profiles}. An embedding with a prescribed profile across $(X,Y,Z)$ maps the corresponding partition classes into $X$, $Y$ and $Z$ in that order. For profile $P$, these classes are the three original parts of $H$.

\begin{table}[htbp]
  \centering
  \small
  \caption{Acyclic partitions of $H=K_{r,s,t}$ and the graphs induced by their classes.}
  \label{tab-profiles}
  \begin{tabularx}{\linewidth}{@{}lcX@{}}
    \toprule
    Profile & Class sizes & Graphs induced by the classes in $H$ \\
    \midrule
    $P$ & $(r,s,t)$     & Three independent sets \\
    $S$ & $(r-1,s,t+1)$ & Two independent sets and a copy of $K_{1,t}$ \\
    $D$ & $(r-2,s+1,t+1)$ & An independent set, a copy of $K_{1,s}$ and a copy of $K_{1,t}$ \\
    \bottomrule
  \end{tabularx}
\end{table}

\Needspace{5\baselineskip}
\vspace{-\intextsep}
\section{Regularity and embedding the profiles}\label{sec-regularity}
For disjoint nonempty vertex sets $X,Y$ in a graph $G$, let $e_G(X,Y)$ be the number of edges between them and put $d_G(X,Y)=e_G(X,Y)/(|X||Y|)$.
The pair $(X,Y)$ is \emph{$\varepsilon$-regular} in $G$ if $|d_G(X',Y')-d_G(X,Y)|\le\varepsilon$ whenever $X'\subseteq X$ and $Y'\subseteq Y$ satisfy $|X'|\ge\varepsilon|X|$ and $|Y'|\ge\varepsilon|Y|$.

We use Szemer\'edi's regularity lemma~\cite{Szemeredi1978} in the form stated by Koml\'os and Simonovits~\cite[Theorem~1.7]{KomlosSimonovits1996}. We apply it with parameter $\varepsilon/2$ to accommodate the non-strict subset-size inequalities in our definition of $\varepsilon$-regularity.

\begin{lemma}[\cite{Szemeredi1978,KomlosSimonovits1996}]\label{lem1}
	For every $0<\varepsilon<1$ and every positive integer $m_0$, there are integers $M$ and $n_0$ such that every graph $G$ on $n\ge n_0$ vertices has a partition $V_0,V_1,\ldots,V_{\ell}$ with $m_0\le \ell\le M$, $|V_0|<\varepsilon n$, and $|V_1|=\cdots=|V_{\ell}|$.
	All but at most $\varepsilon {\ell}^2$ of the pairs $(V_i,V_j)$ with $1\le i<j\le \ell$ are $\varepsilon$-regular.
\end{lemma}
To estimate the minimum degree of the reduced graph, we need a bound on the number of irregular pairs at each cluster.

\begin{corollary}\label{thm-regularity}
For every $0<\varepsilon<1$, there exists an integer $M$ such that for all sufficiently large $n$, every $n$-vertex graph $G$ has a partition $V(G)=V_0\cup V_1\cup\cdots\cup V_\ell$ with $1/\varepsilon\le \ell\le M$, $|V_0|\le\varepsilon n$ and $|V_1|=\cdots=|V_\ell|$.
For each $i\in[\ell]$, at most $\varepsilon \ell$ indices $j\ne i$ give a pair $(V_i,V_j)$ that is not $\varepsilon$-regular in $G$.
\end{corollary}

\begin{proof}
Apply Lemma~\ref{lem1} with parameter $\varepsilon^2/16$ and $m_0=\lceil2/\varepsilon\rceil$, obtaining $\ell_0$ clusters with $m_0\le \ell_0\le M$.
Call a pair bad if it is not $(\varepsilon^2/16)$-regular.
Let $b$ count the clusters in at least $\varepsilon \ell_0/2$ bad pairs. Counting incidences gives $b\varepsilon \ell_0/2\le 2(\varepsilon^2\ell_0^2/16)$, so $b\le\varepsilon \ell_0/4$.
Move these $b$ clusters into $V_0$.
Each has at most $n/\ell_0$ vertices, so $|V_0|\le(\varepsilon^2/16+\varepsilon/4)n\le\varepsilon n$.
The remaining $\ell$ clusters have equal size, where $\ell=\ell_0-b\ge \ell_0/2\ge 1/\varepsilon$.
Each belongs to fewer than $\varepsilon \ell_0/2\le\varepsilon \ell$ bad pairs, and every other pair is $\varepsilon$-regular since $\varepsilon^2/16<\varepsilon$.
\end{proof}

We also use the following degree estimate and slicing property of a regular pair (cf.~\cite[Facts~1.3 and~1.5]{KomlosSimonovits1996}).

\begin{lemma}[\cite{KomlosSimonovits1996}]\label{lem-regularity}
Let $(X,Y)$ be an $\varepsilon$-regular pair of density $d$ in $G$.
	\begin{itemize}
		\item [(i)] If $Y'\subseteq Y$ and $|Y'|\ge \varepsilon|Y|$, then fewer than $\varepsilon|X|$ vertices $x\in X$ satisfy $|N_G(x;Y')|<(d-\varepsilon)|Y'|$.
		\item [(ii)] For $a\ge \varepsilon$, $X'\subseteq X$ and $Y'\subseteq Y$, if $|X'|\ge a|X|$ and $|Y'|\ge a|Y|$, then $|d_G(X',Y')-d|\le \varepsilon$ and $(X',Y')$ is $(2\varepsilon/a)$-regular.
	\end{itemize}
\end{lemma}

The next corollary follows from Lemma~\ref{lem-regularity}(i) with $Y'=N_G(x;Y)$, since $d-\varepsilon\ge\varepsilon$.

\begin{corollary}\label{cor-common neighborhoods}
	Let $\varepsilon>0$ and $G$ be a graph.
	Suppose $(X,Y)$ is $\varepsilon$-regular in $G$ with density $d\ge 2\varepsilon$.
	If $x\in X$ satisfies $|N_G(x;Y)|\ge (d-\varepsilon)|Y|$, then all but at most $\varepsilon|X|$ vertices $x'\in X$ satisfy $|N_G(x;Y)\cap N_G(x';Y)|\ge (d-\varepsilon)^2|Y|$.
\end{corollary}

We use the following tree-embedding lemma to find stars inside a single cluster.

\begin{lemma}[\cite{HanMorrisWangYang2024}]
	\label{lem-embed a tree}
	Let $T$ be a tree on $t\ge2$ vertices and let $G$ be a graph.
	If $X\subseteq V(G)$ satisfies $|X|>(t-1)\alpha(G)$,
	then $G[X]$ contains a copy of $T$.
\end{lemma}

We next show how to embed the profiles $P$, $S$ and $D$ across three clusters of $G$. Regularity provides large common neighborhoods, and Lemma~\ref{lem-embed a tree} \revised{yields} the stars required for the $S$- and $D$-profiles.

\begin{lemma}\label{lem-X,Y}
For any positive integer $a$ and constants $0<d\le1$ and $\mu>0$, the following holds for all sufficiently large $n$.
Let $G$ be an $n$-vertex graph, and let $X,Y,Z\subseteq V(G)$ be pairwise disjoint sets, each of size at least $\mu n$.
Suppose that $(X,Y)$ and $(X,Z)$ are $\varepsilon$-regular in $G$ with density at least $d$, where $0<\varepsilon\le(d/2)^a/4$.
Then there is an $a$-set $X_0\subseteq X$ whose common neighborhoods in $Y$ and $Z$ have sizes at least $(d/2)^a|Y|$ and $(d/2)^a|Z|$, respectively.
\end{lemma}
\begin{proof}
Choose distinct $x_1,\ldots,x_a\in X$ successively. Starting with $Y_0=Y$ and $Z_0=Z$, let $Y_i$ and $Z_i$ be the common neighborhoods of $x_1,\ldots,x_i$ in $Y$ and $Z$, respectively.
We show by induction on $i$ that the vertices can be chosen such that $|Y_i|\ge(d/2)^i|Y|$ and $|Z_i|\ge(d/2)^i|Z|$.

Suppose the bounds hold for some $i<a$. Since $(d/2)^i\ge4\varepsilon$ Lemma~\ref{lem-regularity}(i) gives that at least $(1-2\varepsilon)|X|$ vertices of $X$ have at least $(d-\varepsilon)|Y_i|$ neighbors in $Y_i$ and at least $(d-\varepsilon)|Z_i|$ neighbors in $Z_i$.
As $\varepsilon\le d/8\le 1/8$, we have $(1-2\varepsilon)|X|\ge3\mu n/4>i$ for large $n$. Choose one of these vertices outside $\{x_1,\ldots,x_i\}$ as $x_{i+1}$.
Then $|Y_{i+1}|\ge(d-\varepsilon)|Y_i|\ge(d/2)^{i+1}|Y|$, and similarly for $Z_{i+1}$. This completes our proof.
\end{proof}

\begin{lemma}\label{cor-P&S-embedding}
For any $0<d\le1$ and $\mu>0$, there are positive constants $\varepsilon_0=\varepsilon_0(d,H)$ and $\alpha=\alpha(d,H,\mu)$ such that the following holds for all sufficiently large $n$.
Let $G$ be an $n$-vertex graph with $\alpha(G)\le\alpha n$.
Suppose $X,Y,Z$ are disjoint, each of size at least $\mu n$, and all three pairs are $\varepsilon$-regular in $G$ with $\varepsilon\le\varepsilon_0$.
\begin{enumerate}[label=(\roman*)]
  \item If all three densities are at least $d$, then $G$ contains a
  copy of $H$ with profile $P$ and a copy with profile $S$ across $(X,Y,Z)$.
  By relabeling the clusters, each prescribed permutation is also available.
  \item If $d_G(X,Y),d_G(X,Z)\ge d$ and $d_G(Y,Z)\ge 1/2+d$, then $G$
  contains a copy of $H$ with profile $D$ across $(X,Y,Z)$.
\end{enumerate}
\end{lemma}

\begin{proof}
Fix $d$ and $\mu$ and let $\varepsilon_0=\tfrac14(d/2)^r$ and $0<\alpha<\frac{\mu}{t}(d/2)^{r+s-1}$.
In both (i) and (ii), the pairs $(X,Y)$ and $(X,Z)$ have density at least $d$.
For each $a\in\{r-2,r-1,r\}$ we have $\varepsilon\le \varepsilon_0\le(d/2)^a/4$, so Lemma~\ref{lem-X,Y} gives an $a$-set $X_0\subseteq X$ whose common neighborhoods $Y'\subseteq Y$ and $Z'\subseteq Z$ satisfy $|Y'|\ge(d/2)^a|Y|\ge4\varepsilon|Y|$ and $|Z'|\ge(d/2)^a|Z|\ge4\varepsilon|Z|$.

\begin{claim}\label{cl-common-neighbors}
Let $U,V\subseteq V(G)$ be disjoint nonempty sets and let $b>0$.
If every vertex of $V$ has at least $b|U|+s-1$ neighbors in $U$, then $U$ contains $s$ distinct vertices with at least $b^s|V|$ common neighbors in $V$.
\end{claim}

\begin{proof}
For $v\in V$, let $m_v=|N_G(v;U)|$.
Since $m_v-s+1\ge b|U|$, the number of ordered $s$-tuples of distinct vertices in $N_G(v;U)$ is $m_v(m_v-1)\cdots(m_v-s+1)\ge (b|U|)^s$.
Summing over $v\in V$ counts each tuple once for each of its common neighbors in $V$.
There are at most $|U|^s$ possible tuples, so some tuple has at least $b^s|V|$ common neighbors in $V$.
\end{proof}

For (i), take $a\in\{r-1,r\}$. By Lemma~\ref{lem-regularity}(i), all but at most $\varepsilon|Z|$ vertices of $Z$ have at least $(d-\varepsilon)|Y'|$ neighbors in $Y'$.
Let $Z''$ be the set of these vertices in $Z'$. Then $|Z''|\ge |Z'|-\varepsilon|Z|\ge 3|Z'|/4$.
Since $\varepsilon\le d/8$ and $|Y'|\ge(d/2)^r\mu n$, for sufficiently large $n$ we have $(d-\varepsilon)|Y'|\ge(3d/4)|Y'|+s-1$.
Applying Claim~\ref{cl-common-neighbors} with $U=Y'$, $V=Z''$ and $b=3d/4$ gives an $s$-set $Y_0\subseteq Y'$ whose common neighborhood $Z_0$ in $Z''$ satisfies
\[
 |Z_0|\ge (3d/4)^s|Z''|\ge\tfrac34(3d/4)^s|Z'|
       \ge(d/2)^s|Z'|\ge(d/2)^{a+s}\mu n .
\]
If $a=r$, then $|Z_0|\ge t$ for sufficiently large $n$, and any $t$ vertices of $Z_0$ complete the $P$-profile.
If $a=r-1$, then $|Z_0|>t\alpha(G)$ by the choice of $\alpha$. Lemma~\ref{lem-embed a tree} gives a star $K_{1,t}$ in $G[Z_0]$.
Its center together with $X_0$ forms the $r$-vertex part of $H$, while $Y_0$ and the leaves form the other two parts. This gives the $S$-profile.

For (ii), take $a=r-2$. Let $Y''$ consist of the vertices of $Y'$ with at least $(1/2+3d/4)|Z'|$ neighbors in $Z'$.
Since $d_G(Y,Z)\ge1/2+d$ and $\varepsilon\le d/4$, Lemma~\ref{lem-regularity}(i) gives $|Y''|\ge |Y'|-\varepsilon|Y|\ge3|Y'|/4$.
Since $\lceil2s/d\rceil\le3t/d\le t(2/d)^s$, we have
\[
 \lceil2s/d\rceil\,\alpha(G)<(d/2)^{r-1}\mu n\le |Y'|/2<|Y''|.
\]
Lemma~\ref{lem-embed a tree} thus gives a star in $G[Y'']$ with center $y$ and leaf set $L$ of size $\lceil2s/d\rceil$.

Let $Z''=N_G(y;Z')$. Each leaf in $L$ shares at least $(3d/2)|Z'|$ neighbors in $Z'$ with $y$, by inclusion--exclusion.
Let $Z^*$ consist of the vertices of $Z''$ with at least $d|L|$ neighbors in $L$. Counting edges between $Z''$ and $L$ gives
\[
 (3d/2)|Z'||L|\le e_G(Z'',L)\le d|Z''||L|+|Z^*||L|\le d|Z'||L|+|Z^*||L|,
\]
so $|Z^*|\ge(d/2)|Z'|$. Since $|L|\ge2s/d$, every vertex of $Z^*$ has at least $(d/2)|L|+s-1$ neighbors in $L$.
Applying Claim~\ref{cl-common-neighbors} with $U=L$, $V=Z^*$ and $b=d/2$, we obtain $s$ leaves with at least
\[
 (d/2)^s|Z^*|\ge(d/2)^{s+1}|Z'|\ge(d/2)^{r+s-1}\mu n>t\alpha(G)
\]
common neighbors in $Z^*$. These vertices are also adjacent to $y$ and contain a $K_{1,t}$ by Lemma~\ref{lem-embed a tree}.
The two stars are completely joined to each other and to $X_0$. Their centers together with $X_0$ form the $r$-vertex part, and their leaves give the other two parts of profile~$D$.
\end{proof}

\section[Almost-perfect tilings]{Almost-perfect tilings}\label{sec-almost}
For $0<\varepsilon<1$ and $0<d\le1$, apply Corollary~\ref{thm-regularity} with parameter $\varepsilon$ to a sufficiently large graph $G$, obtaining a partition $V_0,V_1,\ldots,V_\ell$.
The \emph{reduced multigraph} $R$ on $[\ell]$ joins distinct $i,j$ precisely when $(V_i,V_j)$ is $\varepsilon$-regular of density at least $d$.
This edge is double if $d_G(V_i,V_j)\ge1/2+d$ and single otherwise.
We first find a perfect fractional tiling of $R$ using the $S$- and $D$-profiles.
We then apply Lemma~\ref{cor-P&S-embedding} to embed vertex-disjoint copies of $H$ covering almost all of $V(G)$.

For $u\in V(R)$, let $N(u)$ be its neighborhood in the support graph and $N_2(u)$ the set of its neighbors joined to $u$ by a double edge.
Counting edges with multiplicity gives the \emph{weighted degree} $d_R^w(u)=|N(u)|+|N_2(u)|$. Let $\delta^w(R)=\min_{u\in V(R)}d_R^w(u)$.

An \textit{$S$-unit} is a triangle of the support graph with the weights $r-1,s,t+1$ assigned to its vertices in any order.
A \emph{$D$-unit} is such a triangle with weights $r-2,s+1,t+1$, where the vertices receiving $s+1$ and $t+1$ are joined by a double edge.
Let $\Tcal$ be the family of all units, and let $c_T(u)$ denote the weight of a unit $T$ at a vertex $u$, with $c_T(u)=0$ when $u$ is not used.
Each unit has total weight $h$.

Write {$\mathbb{R}_{\ge 0}$} for the set of non-negative real numbers. For a function $\omega:\Tcal\to\mathbb{R}_{\ge0}$, define the \emph{load} at $u$ by
\[
  L_\omega(u)=\sum_{T\in\Tcal}c_T(u)\,\omega(T).
\]
We call $\omega$ a \emph{fractional profile tiling of $R$} if $L_\omega(u)\le 1$ for every $u\in V(R)$.
Such a tiling is \emph{perfect} if $L_\omega(u)=1$ for every $u\in V(R)$.

\begin{theorem}\label{thm-fractional-profile}
Every loopless multigraph $R$ on $\ell\ge1$ vertices with edge multiplicity at most two and $\delta^w(R)\ge\left(1+\frac{r-2}{h}\right)\ell$ has a perfect fractional profile tiling.
\end{theorem}

\begin{proof}
Let $f:V(R)\to\mathbb R_{\ge0}$ be a \emph{fractional cover}, such that $f(T):=\sum_{u\in V(R)}c_T(u)f(u)\ge1$ for every $T\in\Tcal$. We claim that
\begin{equation}\label{eq-profile-cover-bound}
  \sum_{u\in V(R)}f(u)\ge \ell/h.
\end{equation}
It suffices to prove \eqref{eq-profile-cover-bound} when $2h\mid \ell$.
Indeed, replace each $u\in V(R)$ by an independent set $B_u$ of size $2h$, giving each pair in $B_u\times B_v$ the multiplicity of $uv$ for $u\ne v$.
We denote the resulting graph by $R^*$.
Write the vertices of $R^*$ as the pairs $(u,i)$ with $u\in V(R)$ and $i\in\{1,\ldots,2h\}$. 
Thus, for fixed $(u,i)$, we have $d^w_{R^*}((u,i))=2h\,d_R^w(u)$. Since $|V(R^*)|=2h\ell$, the minimum weighted degree condition holds in $R^*$ with $2h\ell$ in place of $\ell$.
Define $f^*((u,i))=f(u)$ for every $(u,i)\in V(R^*)$.
 Each unit of $R^*$ meets three distinct sets $B_u$ and projects to a unit of $R$ with the same weights and edge multiplicities. Thus $f^*$ is a fractional cover.
The divisible case gives
\[
  2h\sum_{u\in V(R)}f(u)=\sum_{x\in V(R^*)}f^*(x)\ge\frac{|V(R^*)|}{h}=2\ell,
\]
as required. Henceforth assume $2h\mid \ell$.

Put $d=(h+r-2)\ell/(2h)$. Since $2|N(u)|\ge d_R^w(u)\ge2d>\ell$ for every $u$, any two vertices have a common neighbor and each vertex is incident with a double edge.
Choose $v$ minimizing $f$ on $V(R)$, then choose $x,x'$ minimizing $f$ on $N(v),N_2(v)$, respectively.
Choose $z,z'$ similarly in $N(v)\cap N(x)$ and $N(v)\cap N(x')$.
By definition,
the triangle $(v,x,z)$ with weights $(t+1,s,r-1)$ gives an $S$-unit $T_S$. Since $vx'$ is double, the triangle $(v,x',z')$ with weights $(t+1,s+1,r-2)$ gives a $D$-unit $T_D$.

Let $a=\min\{\ell/h,\,|N(v)|-d\}$. Together with $b=\ell/h-a$ and $|N(v)|\ge d$, $a$ and $\ell/h-a$ are non-negative integers.
For every $y\in N(v)$, we have
\[
|N(v)\cap N(y)|\ge |N(v)|+|N(y)|-\ell
     \ge a+2d-\ell
     =(r-1)a+(r-2)(\ell/h-a).
\]
We can therefore choose disjoint sets $Z\subseteq N(v)\cap N(x)$ and $Z'\subseteq N(v)\cap N(x')$ of sizes $(r-1)a$ and $(r-2)(\ell/h-a)$, respectively.
Next choose $X'\subseteq N_2(v)\setminus(Z\cup Z')$ of size $(s+1)(\ell/h-a)$. This is immediate if $a=\ell/h$.
Otherwise $a=|N(v)|-d$, so $|N_2(v)|\ge 2d-|N(v)|=d-a$.
Since $t\ge s$ gives $d\ge(r+s-1)\ell/h$, we have
\[
 |N_2(v)\setminus(Z\cup Z')|\ge d-2a-(r-2)\ell/h\ge (s+1)\ell/h-2a\ge(s+1)(\ell/h-a).
\]

Choose $X\subseteq N(v)\setminus(Z\cup Z'\cup X')$ of size $sa$, which is possible since $|Z|+|Z'|+|X'|+sa=(r+s-1)\ell/h\le d$.
Let $W$ consist of the remaining $(t+1)\ell/h$ vertices.
By the choices of $v,x,z,x',z'$, the weights on $W,X,Z,X',Z'$ are bounded below by $f(v),f(x),f(z),f(x'),f(z')$, respectively. Hence
\[
\begin{aligned}
	\sum_{u\in V(R)}f(u)
		\ge& (r-1)af(z)+(r-2)(\ell/h-a)f(z')+(s+1)(\ell/h-a)f(x')\\
	&+saf(x)+(t+1)\ell f(v)/h\\
	=&a\bigl((t+1)f(v)+s f(x)+(r-1)f(z)\bigr)\\
	 &+(\ell/h-a)\bigl((t+1)f(v)+(s+1)f(x')+(r-2)f(z')\bigr)\\
	=&a f(T_S)+(\ell/h-a)f(T_D)\ge \ell/h,
\end{aligned}
\]
where the last inequality holds because $f(T_S)\ge 1$ and $f(T_D)\ge 1$. Therefore, \eqref{eq-profile-cover-bound} holds for every $\ell$.

The linear program maximizing $\sum_{T\in\Tcal}\omega(T)$ subject to $\omega\ge0$ and $L_\omega(u)\le1$ for all $u$ has one dual variable $f(u)\ge0$.
Its dual minimizes $\sum_{u\in V(R)}f(u)$ subject to $f(T)\ge1$ for every $T\in\Tcal$.
By \eqref{eq-profile-cover-bound}, the dual optimum is $\ell/h$, attained by $f\equiv1/h$ since each unit has total weight $h$.
Strong duality therefore gives a fractional profile tiling $\omega$ with $\sum_{T\in\Tcal}\omega(T)=\ell/h$.
Using $\sum_{u\in V(R)}c_T(u)=h$ for each unit $T$, we obtain
\[
  \sum_{u\in V(R)}L_\omega(u)
  =\sum_{T\in\Tcal}\omega(T)\sum_{u\in V(R)}c_T(u)
  =h\sum_{T\in\Tcal}\omega(T)=\ell.
\]
Since each of the $\ell$ loads is at most one, equality holds at every vertex. Thus $\omega$ is perfect.
\end{proof}

\begin{theorem}\label{thm-almost-tiling}
  For every $\gamma,\xi>0$, there exists $\alpha>0$ such that for all sufficiently large $n$, every $n$-vertex graph $G$ with $\delta(G)\ge(\delta_{r,s,t}+\gamma)n$ and $\alpha(G)\le\alpha n$ contains an $H$-tiling leaving at most $\xi n$ vertices uncovered.
\end{theorem}

\begin{proof}
We may assume $\gamma\le1/4$ and $\xi\le1$.
Set $d=\gamma/20$.
For density $d/2$, the proof of Lemma~\ref{cor-P&S-embedding} gives $\varepsilon_0=\tfrac14(d/4)^r$.
Set $\varepsilon=\xi\varepsilon_0/4$.
Since $\varepsilon_0\le d=\gamma/20\le1/80$ and $\xi\le1$, we have $\varepsilon\le \min\{d/4,\xi/8\}$.
Let $M$ be the upper bound given by Corollary~\ref{thm-regularity}.
Choose $\alpha$ as in Lemma~\ref{cor-P&S-embedding} for density $d/2$ and size parameter $\mu=\xi/(8M)$.
Take $n$ sufficiently large for Corollary~\ref{thm-regularity} and Lemma~\ref{cor-P&S-embedding} to apply and to ensure $12h\binom{M}{3}\le\mu n=\xi n/(8M)$.
Apply Corollary~\ref{thm-regularity} to $G$ with parameter $\varepsilon$ and form the reduced multigraph $R$ from the regular pairs of density at least $d$.
Let $m=|V_1|=\cdots=|V_\ell|$ denote the number of vertices in each cluster.

\begin{claim}
	$R$ has a perfect fractional profile tiling $\omega$.
\end{claim}
\begin{proof}
Fix $i\in[\ell]$. In the degree sum over $V_i$, neighbors in $V_0\cup V_i$ contribute at most $m(|V_0|+m-1)$.
By Corollary~\ref{thm-regularity}, at most $\varepsilon \ell$ pairs incident with $V_i$ are irregular. These contribute at most $\varepsilon \ell m^2$ edges, and regular pairs of density below $d$ contribute at most $d\ell m^2$.
A single edge at $i$ in $R$ accounts for at most $(1/2+d)m^2$ edges of $G$, and a double edge for at most $m^2\le2(1/2+d)m^2$. Thus
\[
 m\delta(G)\le\sum_{v\in V_i}d_G(v)
 \le m(|V_0|+m-1)+\varepsilon\ell m^2+d\ell m^2+(1/2+d)m^2d_R^w(i).
\]
Dividing by $m$ and using $|V_0|\le\varepsilon n$, $\ell m\le n$ and $m\le n/\ell\le\varepsilon n$ gives
\[
 \begin{aligned}
 (1/2+d)m\,d_R^w(i)
 &\ge \delta(G)-|V_0|-(m-1)-(\varepsilon+d)\ell m\\
 &\ge \delta(G)-(d+3\varepsilon)n
 \ge 2(1/2+d)\delta_{r,s,t}n.
 \end{aligned}
\]
The last inequality follows from $d+3\varepsilon+2d\delta_{r,s,t}<4d<\gamma$, since $\varepsilon\le d/4$ and $\delta_{r,s,t}<2/3$.
Thus $\delta^w(R)\ge 2\delta_{r,s,t}n/m\ge\bigl(1+\frac{r-2}{h}\bigr)\ell$ by the arbitrariness of $i$. Theorem~\ref{thm-fractional-profile} gives the required tiling.
\end{proof}

Choose a family of pairwise vertex-disjoint copies of $H$, each assigned to a unit $T\in\Tcal$ and realizing its prescribed profile on the corresponding three clusters.
Writing $N_T$ for the number assigned to $T$, maximize $\sum_{T\in\Tcal}N_T$ subject to $N_T\le\lceil(1-\xi/2)m\omega(T)\rceil$ for every $T$.

\begin{claim}\label{cl-profile-counts}
	$N_T=\lceil(1-\xi/2)m\omega(T)\rceil$ for every $T$.
\end{claim}
\begin{proof}
Suppose that $N_{T'}<\lceil(1-\xi/2)m\omega(T')\rceil$ for some $T'\in\Tcal$.
Since $\ell m=n-|V_0|\ge n/2$ and $\ell\le M$, we have $m\ge n/(2M)$.
Each triple of vertices of $R$ supports at most $3!$ units of each type, so $h|\Tcal|\le 2\cdot3!\,h\binom{\ell}{3}\le 12h\binom{M}{3}\le\mu n\le\xi m/4$.
For each vertex $i$ of the triangle underlying $T'$, let $U_i$ be the set of unused vertices in $V_i$.
Since $c_{T'}(i)>0$ and $\lceil x\rceil\le x+1$, we have
\[
\begin{aligned}
  m-|U_i|&=\sum_{T\in\Tcal}c_T(i)N_T
  <\sum_{T\in\Tcal}c_T(i)\lceil(1-\xi/2)m\omega(T)\rceil\\
  &\le (1-\xi/2)mL_\omega(i)+h|\Tcal|\le (1-\xi/4)m,
\end{aligned}
\]
where we used $c_T(i)\le h$ and $L_\omega(i)=1$.
Thus $|U_i|>\xi m/4\ge\mu n$.

For each edge $ij$ of the triangle underlying $T'$, let $A\subseteq U_i$ and $B\subseteq U_j$ have sizes at least $\varepsilon_0|U_i|$ and $\varepsilon_0|U_j|$, respectively.
	Since {$|U_i|,|U_j|>\xi m/4$}, we have {$|A|,|B|>\varepsilon_0\xi m/4=\varepsilon m$}. Applying the {$\varepsilon$}-regularity of {$(V_i,V_j)$} to both {$(A,B)$} and {$(U_i,U_j)$}, we obtain
\[|d_G(A,B)-d_G(U_i,U_j)|
 \le |d_G(A,B)-d_G(V_i,V_j)|+|d_G(U_i,U_j)-d_G(V_i,V_j)|
 \le 2\varepsilon\le\varepsilon_0.
 \]
Thus $(U_i,U_j)$ is $\varepsilon_0$-regular.
Since $\varepsilon\le d/4$, the density of $(U_i,U_j)$ is at least $d/2$, and at least $1/2+d/2$ if $ij$ is double.
Lemma~\ref{cor-P&S-embedding} therefore gives a further copy of $H$ realizing $T'$ in the unused sets. Adding it respects the bound on $N_{T'}$, contradicting maximality.
\end{proof}

Since $\omega$ is perfect, we have
\[
  \ell=\sum_{i=1}^\ell L_\omega(i)
   =\sum_{i=1}^\ell\sum_{T\in\Tcal}c_T(i)\,\omega(T)
   =\sum_{T\in\Tcal}\omega(T)\sum_{i=1}^\ell c_T(i)
   =h\sum_{T\in\Tcal}\omega(T),
\]
where the last equality follows from $\sum_{i=1}^\ell c_T(i)=h$ for every $T\in\Tcal$.
By Claim~\ref{cl-profile-counts}, $N_T\ge(1-\xi/2)m\omega(T)$ for every $T\in\Tcal$.
Hence the number of uncovered vertices satisfies
\[
\begin{aligned}
  n-h\sum_{T\in\Tcal}N_T
  &\le n-(1-\xi/2)mh\sum_{T\in\Tcal}\omega(T)=n-(1-\xi/2)\ell m\\
  &=|V_0|+\tfrac{\xi}{2}\ell m\le \tfrac{\xi n}{8}+\tfrac{\xi n}{2}<\xi n,
\end{aligned}
\]
where we used $\ell m=n-|V_0|$ and $|V_0|\le\varepsilon n\le\xi n/8$.
\end{proof}

\section{Perfect tilings via absorption}\label{sec-absorption}
We use the profiles {$P$} and {$S$} to find a large closed set. We adopt the terminology of Han, Morris, Wang and Yang~\cite[Section~3.3]{HanMorrisWangYang2024}.
Let $G$ be an $n$-vertex graph.
For distinct $u,v\in V(G)$, an \emph{$H$-connector} for $u,v$ is a set $S\subseteq V(G)\setminus\{u,v\}$ such that $G[S\cup\{u\}]$ and $G[S\cup\{v\}]$ each have an $H$-factor.
For $\xi\ge0$ and a positive integer $k$, a set $U\subseteq V(G)$ is \emph{$(H,\xi,k)$-closed} in $G$ if, for every pair of distinct vertices $u,v\in U$ and every $W\subseteq V(G)$ with $|W|\le \xi $, there is an $H$-connector $S$ for $u,v$ with $S\cap W=\varnothing$ and $|S|\le hk-1$.
Given a partition $\Pcal$ of $V(G)$, the \emph{index vector} of $X\subseteq V(G)$ is $(|X\cap A|)_{A\in\Pcal}$. Write $\e_A$ for the unit vector corresponding to $A\in\Pcal$.

\begin{lemma}[\cite{HanMorrisWangYang2024}]\label{lem-cited-transferral}
For any graph $H$ on $h\ge3$ vertices, positive integer $k$ and $\xi>0$, the following holds for all sufficiently large $n$.
Let $G$ be an $n$-vertex graph and let $\Pcal$ be a partition of $V(G)$ into $(H,\xi n,k)$-closed sets.
Fix distinct $A,B\in\Pcal$. Suppose there are vectors $\mathbf x,\mathbf y$ with $\mathbf x-\mathbf y=\e_A-\e_B$ such that, for every $W\subseteq V(G)$ of size at most $\xi n$, $G-W$ contains copies of $H$ with index vectors $\mathbf x$ and $\mathbf y$ with respect to $\Pcal$.
Then $A\cup B$ is $(H,\xi n/2,2hk)$-closed in $G$.
\end{lemma}

\begin{lemma}\label{lem-closed-core}
For every $\gamma>0$, there exist $\alpha,\xi>0$ and a positive integer $k$ such that the following holds for all sufficiently large $n$.
Every $n$-vertex graph $G$ with $\delta(G)\ge(1/2+\gamma)n$ and $\alpha(G)\le\alpha n$ contains a set $U$ that is $(H,\xi n,k)$-closed in $G[U]$ and satisfies $|V(G)\setminus U|\le\gamma n/(2(h+1))$.
\end{lemma}

\begin{proof}
We may assume $0<\gamma<1/2$, since otherwise no such graph exists.
Set
\[
 d=\frac{\gamma}{16},\qquad
 a=\frac{\gamma^2}{16^3}=\left(\frac{\gamma}{64}\right)^2\qquad\text{and}\quad
 \varepsilon=\min\left\{\frac{\gamma}{6(h+1)},\frac18\left(\frac{\gamma}{64}\right)^{r+2}\right\}.
\]
Let $M$ be the upper bound on the number of clusters given by Corollary~\ref{thm-regularity}.
For density $d/2=\gamma/32$ and size parameter $\mu=a/(2M)=\gamma^2/(2\cdot16^3 M)$, the proof of Lemma~\ref{cor-P&S-embedding} allows us to take
\[
 \varepsilon_0=\frac14\left(\frac{\gamma}{64}\right)^r\qquad\text{and}\quad
 \alpha=\frac{\mu}{2t}\left(\frac{\gamma}{64}\right)^{r+s-1}
       =\frac{1}{4Mt}\left(\frac{\gamma}{64}\right)^{r+s+1}.
\]
The choice of $\varepsilon$ and the bound $\varepsilon_0\le1/4$ give
\begin{equation}\label{eq-core-regularity}
3\varepsilon\le\frac{\gamma}{2(h+1)},\qquad
 \frac{2\varepsilon}{a}\le\varepsilon_0\qquad\text{and}\quad
 8\varepsilon\le a\le d=\frac{\gamma}{16}.
\end{equation}
For $0\le b<M$, let
$\xi_b=\frac{\gamma^2}{16^4 M\,2^b}$ and $k_b=2(2h)^b$.
We prove the lemma with
\[
 \xi=\frac{\xi_{M-1}}{2}=\frac{\gamma^2}{16^4 M\,2^M}
 \qquad\text{and}\qquad k=k_{M-1}=2(2h)^{M-1}.
\]
Take $n$ large enough for Corollary~\ref{thm-regularity} and Lemma~\ref{cor-P&S-embedding} to apply, and for Lemma~\ref{lem-cited-transferral} to apply to graphs of order at least $n/2$ for all $M$ pairs $(\xi_b,k_b)$.

Apply Corollary~\ref{thm-regularity} to $G$, with exceptional set $V_0$ and clusters $V_1,\ldots,V_\ell$ of size $m$, where $1/\varepsilon\le\ell\le M$.
Since $|V_0|\le\varepsilon n\le n/2$ and $1/\varepsilon\le\ell\le M$, we have
\begin{equation}\label{eq-core-cluster-size}
 \frac{n}{2M}\le\frac{n}{2\ell}\le m=\frac{n-|V_0|}{\ell}\le\frac{n}{\ell}\le\varepsilon n.
\end{equation}
Let $R$ be the simple reduced graph on $[\ell]$ in which $i$ and $j$ are adjacent if and only if $(V_i,V_j)$ is $\varepsilon$-regular of density at least $d$.
Fix $i\in[\ell]$. By Corollary~\ref{thm-regularity}, the irregular pairs incident with $V_i$ contribute at most $\varepsilon\ell m^2$ edges. Regular pairs of density below $d$ contribute at most $d\ell m^2$, and each neighbor of $i$ in $R$ contributes at most $m^2$. Thus
\[
 m\delta(G)\le \sum_{v\in V_i}d_G(v)
 \le m(|V_0|+|V_i|)+\varepsilon\ell m^2+d\ell m^2+d_R(i)m^2.
\]
Dividing by $m$ and using $|V_0|\le\varepsilon n$, $\ell m\le n$ and \eqref{eq-core-cluster-size} gives
\[
 m\,d_R(i)\ge\delta(G)-|V_0|-m-(\varepsilon+d)\ell m
 \ge (1/2+\gamma-d-3\varepsilon)n.
\]
Since $d+3\varepsilon\le4d=\gamma/4$ by \eqref{eq-core-regularity} and $n\ge\ell m$, we obtain $\delta(R)\ge(1/2+3\gamma/4)\ell>\ell/2$.
Thus any two vertices of $R$ have a common neighbor. In particular, $R$ is connected and every edge lies in a triangle.

For each $i$, fix a triangle $ipq$ in $R$.
Let $U_i$ consist of the vertices $u\in V_i$ with at least $(d_G(V_i,V_j)-\varepsilon)m$ neighbors in $V_j$ for both $j=p,q$.
By Lemma~\ref{lem-regularity}(i),
\begin{equation}\label{eq-|V_i-U_i|}
	|V_i\setminus U_i|\le2\varepsilon m.
\end{equation}
Let $U=\bigcup_{i=1}^{\ell}U_i$. By \eqref{eq-core-regularity} and \eqref{eq-|V_i-U_i|}, we have
\[
 n-|U|=|V_0|+\sum_{i=1}^{\ell}|V_i\setminus U_i|
 \le\varepsilon n+2\varepsilon\ell m\le3\varepsilon n\le\frac{\gamma n}{2(h+1)}.
\]
In particular, $|U|\ge n/2$.
Since $|U|\le\ell m\le Mm$, we have $\xi_0|U|\le\gamma^2m/16^4$.
By \eqref{eq-core-cluster-size}, $m\ge16^4/\gamma^2$ for sufficiently large $n$.
Since $8\varepsilon\le\gamma^2/16^3$ by \eqref{eq-core-regularity}, we obtain
\begin{equation}\label{eq-core-available}
6\varepsilon m+2\xi_0|U|+2
 \le (12+2+2)\frac{\gamma^2m}{16^4}
 =\frac{\gamma^2m}{16^3}=am.
\end{equation}

For any triangle of $R$, take a subset of size at least $am=\gamma^2m/16^3$ in each of its three clusters.
By Lemma~\ref{lem-regularity}(ii) and \eqref{eq-core-regularity}, the restricted pairs are $\varepsilon_0$-regular and have density at least $d-\varepsilon\ge\gamma/32$.
By \eqref{eq-core-cluster-size}, each subset has size at least $\gamma^2n/(2\cdot16^3 M)=\mu n$.
Thus Lemma~\ref{cor-P&S-embedding}(i) gives copies of $H$ with profiles $P$ and $S$ in any prescribed order.

\begin{claim}
 $U_i$ is $(H,\xi_0|U|,2)$-closed in $G[U]$.
\end{claim}

\begin{proof}
For $j\in\{p,q\}$, let $d_j=d_G(V_i,V_j)$. By \eqref{eq-core-regularity} and the definition of $U_i$, we have $d_j\ge\gamma/16\ge2\varepsilon$ and $|N_G(u;V_j)|\ge(d_j-\varepsilon)m$ for a fixed $u\in U_i$. 
Applying Corollary~\ref{cor-common neighborhoods} to both pairs, we see that all but at most $2\varepsilon m$ vertices $z\in U_i\setminus\{u\}$ satisfy
\[
 |N_G(u;V_j)\cap N_G(z;V_j)|\ge(d_j-\varepsilon)^2m\ge(\gamma/32)^2m=4am.
\]
For each such $z$, we construct an $H$-connector of size $h-1$ for $u,z$ avoiding any $W'\subseteq U$ of size at most $2\xi_0|U|$.

Put $X=U_i\setminus(W'\cup\{u,z\})$, and let $Y$ and $Z$ be the common neighbors of $u,z$ in $U_p\setminus W'$ and $U_q\setminus W'$, respectively.
By \eqref{eq-|V_i-U_i|} and \eqref{eq-core-available}, for each $j\in\{i,p,q\}$, at most $2\varepsilon m+|W'|+2\le am$ vertices of $V_j$ lie outside $U_j\setminus(W'\cup\{u,z\})$. Hence $|X|\ge(1-a)m\ge\gamma^2m/16^3$ and $|Y|,|Z|\ge4am-am=3\gamma^2m/16^3$.
Embed the profile $P$ across $(X,Y,Z)$ and delete one of its $r$ vertices in $X$.
Either $u$ or $z$ can replace that vertex, since both are adjacent to every selected vertex in $Y\cup Z$.
The remaining $h-1$ vertices form the desired connector.

Take arbitrary distinct $u,v\in U_i$ and $W\subseteq U$ with $|W|\le\xi_0|U|$.
The common-neighbor bound excludes at most $2\varepsilon m$ candidates for each of $u,v$. By \eqref{eq-|V_i-U_i|} and \eqref{eq-core-available}, at least $m-6\varepsilon m-|W|-2\ge(1-\gamma^2/16^3)m>0$ vertices of $U_i\setminus(W\cup\{u,v\})$ satisfy both bounds. Fix such a $z$.
Choose an $H$-connector $S_1$ of size $h-1$ for $u,z$ avoiding $W\cup\{v\}$, and then an $H$-connector $S_2$ of size $h-1$ for $z,v$ avoiding $W\cup S_1\cup\{u\}$.
Both forbidden sets have size at most $\xi_0|U|+h\le2\xi_0|U|$ for large $n$, since $|U|\ge n/2$.
Then $S=S_1\cup\{z\}\cup S_2$ avoids $W$ and has size $2h-1$.
The copies on $S_1\cup\{u\}$ and $S_2\cup\{z\}$ form an $H$-factor in $G[S\cup\{u\}]$, and those on $S_1\cup\{z\}$ and $S_2\cup\{v\}$ form one in $G[S\cup\{v\}]$. Thus $S$ is the required connector.
\end{proof}

	Fix the partition {$\Pcal=\{U_1,\ldots,U_\ell\}$} of {$U$}.
	For $I\subseteq[\ell]$, let $A_I=\bigcup_{i\in I}U_i$. We show by induction on $b$ that for each $0\le b<\ell$, there is an $I$ of size $b+1$ such that $A_I$ is $(H,\xi_b|U|,k_b)$-closed in $G[U]$.
For $b=0$, the claim gives the result with $I=\{1\}$.
Suppose $b<\ell-1$ and fix such an $I$. Since $R$ is connected and every edge lies in a triangle, there is a triangle $ipq$ with $i\in I$ and $p\notin I$.
Let $W\subseteq U$ be arbitrary with $|W|\le\xi_b|U|$ and put $X_j=U_j\setminus W$ for $j\in\{i,q,p\}$.
By \eqref{eq-|V_i-U_i|} and \eqref{eq-core-available}, using $\xi_b\le\xi_0$, we have $|X_j|\ge m-2\varepsilon m-|W|\ge(1-a)m\ge\gamma^2m/16^3$.
The embedding observation following \eqref{eq-core-available} gives a copy of $H$ with profile $P$ and a copy with profile $S$ across $(X_i,X_q,X_p)$.

Consider the partition $\{A_I\}\cup\{U_j:j\notin I\}$ of $U$. All its members are $(H,\xi_b|U|,k_b)$-closed in $G[U]$ by induction and the claim, since $\xi_b\le\xi_0$ and $k_b\ge2$.
Let $B=A_I$ if $q\in I$ and $B=U_q$ otherwise. The two copies have respective index vectors
\[
 \mathbf{x}=r\e_{A_I}+s\e_B+t\e_{U_p}\qquad\text{and}\qquad
 \mathbf{y}=(r-1)\e_{A_I}+s\e_B+(t+1)\e_{U_p}.
\]
These vectors are independent of $W$ and satisfy $\mathbf{x}-\mathbf{y}=\e_{A_I}-\e_{U_p}$. By Lemma~\ref{lem-cited-transferral}, $A_{I\cup\{p\}}$ is $(H,\xi_{b+1}|U|,k_{b+1})$-closed in $G[U]$, since $\xi_{b+1}=\xi_b/2$ and $k_{b+1}=2hk_b$.

Taking $b=\ell-1$ gives $A_I=U$. Since $\ell\le M$ and $|U|\ge n/2$, we have $k_{\ell-1}\le k$ and $\xi_{\ell-1}|U|\ge\xi_{M-1}n/2=\xi n$.
Thus $U$ is $(H,\xi n,k)$-closed in $G[U]$.
\end{proof}

A set $A$ in an $n$-vertex graph $G$ is \emph{$\xi$-absorbing} for $H$ if $G[A\cup L]$ has an $H$-factor whenever $L\subseteq V(G)\setminus A$, $|L|\le\xi n$ and $h\mid(|A|+|L|)$.
For $S\subseteq V(G)$ of size $h$, an \emph{$(H,k)$-absorber} for $S$ is a set $D\subseteq V(G)\setminus S$ such that $|D|\le h^2k$ and both $G[D]$ and $G[D\cup S]$ have $H$-factors.
The following lemma is the special case of~\cite[Lemma~3.10]{HanMorrisWangYang2024} obtained by taking $\Pcal=\{V(G)\}$.

\begin{lemma}[\cite{HanMorrisWangYang2024}]\label{lem-cited-disjoint-absorbers}
For any graph $H$ on $h\ge3$ vertices, positive integer $k$ and $0<\xi\le1$, the following holds for all sufficiently large $n$.
Let $G$ be an $n$-vertex graph.
Suppose $V(G)$ is $(H,\xi n,k)$-closed in $G$ and $G-W$ contains a copy of $H$ for every $W\subseteq V(G)$ with $|W|\le\xi n$.
Then every $h$-set $S\subseteq V(G)$ has at least $\xi n/(h^3k)$ pairwise disjoint $(H,k)$-absorbers in $G$.
\end{lemma}

We use the selection lemma of Nenadov and Pehova~\cite[Lemma~2.2]{NenadovPehova2020} in the following bounded-size form.
\begin{lemma}[\cite{HanMorrisWangYang2024}]\label{lem-cited-absorber-selection}
For any graph $H$ on $h$ vertices, positive integer $k$ and $\tau>0$, there exists $\xi=\xi(h,k,\tau)>0$ with the following property.
Let $G$ be a graph on $n$ vertices, where $n$ is sufficiently large.
If every $h$-set in $G$ has at least $\tau n$ pairwise disjoint $(H,k)$-absorbers, then $G$ contains a $\xi$-absorbing set for $H$ of size at most $\tau n$.
\end{lemma}

Apply Lemma~\ref{lem-cited-disjoint-absorbers} with $\xi=\xi_{\rm cl}$ and then Lemma~\ref{lem-cited-absorber-selection} with $\tau=\xi_{\rm cl}/(h^3k)$ to obtain the following corollary.

\begin{corollary}\label{cor-closed-absorbing-set}
For any graph $H$ on $h\ge3$ vertices, positive integer $k$ and $0<\xi_{\rm cl}\le1$, there exists $\xi_0=\xi_0(H,k,\xi_{\rm cl})>0$ such that the following holds for all sufficiently large $n$.
Let $G$ be an $n$-vertex graph in which $V(G)$ is $(H,\xi_{\rm cl} n,k)$-closed.
If $G-W$ contains a copy of $H$ for every $W\subseteq V(G)$ with $|W|\le\xi_{\rm cl}n$, then $G$ contains a $\xi_0$-absorbing set for $H$ of size at most $\xi_{\rm cl}n/(h^3k)$.
\end{corollary}

\begin{lemma}[\cite{KuhnOsthusTreglown2009}]\label{lem-cited-vertex-cover}
Let $H$ be a fixed graph with $\chi(H)=3$. For every $\gamma>0$, there exists $n_0$ such that if $G$ has $n\ge n_0$ vertices and $\delta(G)\ge(1/2+\gamma)n$, then each vertex of $G$ lies in a copy of $H$.
\end{lemma}

\begin{lemma}\label{lem-absorbing-set}
For every $\gamma>0$, there exist $\alpha,\xi>0$ such that, for all sufficiently large $n$, every $n$-vertex graph $G$ with $\delta(G)\ge(1/2+\gamma)n$ and $\alpha(G)\le\alpha n$ contains a $\xi$-absorbing set for $H$ of size at most $\gamma n/2$.
\end{lemma}

\begin{proof}
We may assume $0<\gamma<1/2$, since otherwise the degree condition is impossible.
Let $\alpha,\xi_{\rm cl}$ and $k$ be given by Lemma~\ref{lem-closed-core} with parameter $\gamma$.
Decreasing $\xi_{\rm cl}$ if necessary, assume $\xi_{\rm cl}\le\gamma/(2(h+1))$.
Let $\xi_0=\xi_0(H,k,\xi_{\rm cl})>0$ be given by Corollary~\ref{cor-closed-absorbing-set}, and set $\xi=\xi_0/2$.
Let $G$ satisfy the hypotheses with $n$ sufficiently large.

We assert that if $X\subseteq V(G)$ and $|X|\le\gamma n/2$, then every vertex of $G-X$ lies in a copy of $H$ in $G-X$. Indeed,
\begin{equation}\label{eq-absorbing-degree}
 \delta(G-X)\ge\delta(G)-|X|\ge(1/2+\gamma/2)n
 \ge(1/2+\gamma/2)(n-|X|).
\end{equation}
Since $\chi(H)=3$ and $n-|X|\ge n/2$ is sufficiently large, Lemma~\ref{lem-cited-vertex-cover} with parameter $\gamma/2$ proves the assertion.

By Lemma~\ref{lem-closed-core}, there is a set $U$ that is $(H,\xi_{\rm cl}n,k)$-closed in $G[U]$ and satisfies $|B|\le\gamma n/(2(h+1))$, where $B=V(G)\setminus U$.
In particular, $|U|\ge n/2$ and $U$ is $(H,\xi_{\rm cl}|U|,k)$-closed in $G[U]$.
For every $W\subseteq U$ with $|W|\le\xi_{\rm cl}|U|$, we have $|B\cup W|\le\gamma n/(h+1)\le\gamma n/2$.
The assertion with $X=B\cup W$ shows that $G[U]-W$ contains a copy of $H$.
Corollary~\ref{cor-closed-absorbing-set} now gives a $\xi_0$-absorbing set $A_0$ in $G[U]$ with $|A_0|\le\xi_{\rm cl}|U|/(h^3k)\le\gamma n/(2(h+1))$. Hence
\begin{equation}\label{eq-absorbing-size}
|A_0|+h|B|\le\frac{\gamma n}{2(h+1)}+\frac{h\gamma n}{2(h+1)}=\frac{\gamma n}{2}.
\end{equation}

Greedily choose pairwise vertex-disjoint copies $H_v$ of $H$ in $G-A_0$, one for each $v\in B$, such that $V(H_v)\cap B=\{v\}$.
When we reach {$v$}, let {$B'$} be the set of vertices of {$B$} that precede {$v$} in this order, and set
$X=A_0\cup(B\setminus\{v\})\cup\bigcup_{w\in B'}V(H_w)$.
Since each earlier copy has $h-1$ vertices outside $B$, we have
\[
 |X|\le |A_0|+|B|-1+(h-1)|B'|\le |A_0|+h|B|\le\gamma n/2
\]
by \eqref{eq-absorbing-size}. Since $v\notin X$, the assertion gives the required copy $H_v$ in $G-X$.

Put $A=A_0\cup\bigcup_{v\in B}V(H_v)$. By \eqref{eq-absorbing-size}, $|A|=|A_0|+h|B|\le\gamma n/2$.
If $L\subseteq V(G)\setminus A$, $|L|\le\xi n$ and $h\mid(|A|+|L|)$, then $L\subseteq U\setminus A_0$, $|L|\le\xi_0n/2\le\xi_0|U|$ and $h\mid(|A_0|+|L|)$.
Since $A_0$ is $\xi_0$-absorbing in $G[U]$, an $H$-factor of $G[A_0\cup L]$ together with the copies $H_v$ gives an $H$-factor of $G[A\cup L]$.
\end{proof}


\begin{proof}[Proof of Theorem~\ref{main-thm}]
We may assume $0<\gamma<1/2$.
Let $\alpha_1,\xi$ be given by Lemma~\ref{lem-absorbing-set} with parameter $\gamma$ and let $\alpha_2$ be given by Theorem~\ref{thm-almost-tiling} with parameters $\gamma/2,\xi$.
Set $\alpha=\min\{\alpha_1,\alpha_2/2\}$.

Let $G$ satisfy the hypotheses for sufficiently large $n$. Since $\delta_{r,s,t}\ge1/2$, we have $\delta(G)\ge(1/2+\gamma)n$. Also $\alpha(G)\le\alpha_1n$, so Lemma~\ref{lem-absorbing-set} gives a $\xi$-absorbing set $A$ of size at most $\gamma n/2$.
Put $G'=G-A$ and $n'=n-|A|\ge n/2$. Then $\alpha(G')\le\alpha n\le\alpha_2n'$ and
\[
  \delta(G')\ge\delta(G)-|A|\ge(\delta_{r,s,t}+\gamma/2)n
  \ge(\delta_{r,s,t}+\gamma/2)n'.
\]
Theorem~\ref{thm-almost-tiling} gives an $H$-tiling $\mathcal M$ in $G'$ leaving a set $L$ of at most $\xi n'\le\xi n$ vertices.
Since $|A|+|L|=n-h|\mathcal M|$ and $h\mid n$, we have $h\mid(|A|+|L|)$.
Thus $G[A\cup L]$ has an $H$-factor, which together with $\mathcal M$ forms an $H$-factor of $G$.
\end{proof}

\renewcommand{\bibfont}{\linespread{1}\footnotesize}
\setlength{\bibsep}{1pt plus 0.5pt minus 0.5pt}





\begin{thebibliography}{99}
\color{black}

\bibitem{AlonYuster1996}
N. Alon, R. Yuster,
\href{https://doi.org/10.1006/jctb.1996.0020}{$H$-factors in dense graphs},
J. Combin. Theory Ser. B 66 (2) (1996) 269--282.

\bibitem{BaloghMollaSharifzadeh2016}
J. Balogh, T. Molla, M. Sharifzadeh,
\href{https://doi.org/10.1002/rsa.20670}{Triangle factors of graphs without large independent sets and of weighted graphs},
Random Struct. Algorithms 49 (4) (2016) 669--693.

\bibitem{ChenHanWangYang2024}
M. Chen, J. Han, G. Wang, D. Yang,
\href{https://doi.org/10.1016/j.jctb.2024.07.005}{$H$-factors in graphs with small independence number},
J. Combin. Theory Ser. B 169 (2024) 373--405.

\bibitem{CorradiHajnal1963}
K. Corr\'adi, A. Hajnal,
\href{https://doi.org/10.1007/BF01895727}{On the maximal number of independent circuits in a graph},
Acta Math. Acad. Sci. Hungar. 14 (3--4) (1963) 423--439.

\bibitem{Dirac1952}
G.A. Dirac,
\href{https://doi.org/10.1112/plms/s3-2.1.69}{Some theorems on abstract graphs},
Proc. Lond. Math. Soc. (3) 2 (1) (1952) 69--81.

\bibitem{Erdos1959}
P. Erd\H{o}s,
\href{https://doi.org/10.4153/CJM-1959-003-9}{Graph theory and probability},
Canad. J. Math. 11 (1959) 34--38.

\bibitem{ErdosHajnalSosSzemeredi1983}
P. Erd\H{o}s, A. Hajnal, V.T. S\'os, E. Szemer\'edi,
\href{https://doi.org/10.1007/BF02579342}{More results on Ramsey--Tur\'an type problems},
Combinatorica 3 (1) (1983) 69--81.

\bibitem{HajnalSzemeredi1970}
A. Hajnal, E. Szemer\'edi, Proof of a conjecture of P. Erd\H{o}s,
in: P. Erd\H{o}s, A. R\'enyi, V.T. S\'os (Eds.),
Combinatorial Theory and Its Applications, II,
Colloq. Math. Soc. J\'anos Bolyai, vol.~4,
North-Holland, Amsterdam, 1970, pp.~601--623.

\bibitem{HanMorrisWangYang2024}
J. Han, P. Morris, G. Wang, D. Yang,
\href{https://doi.org/10.1002/rsa.21182}{A Ramsey--Tur\'an theory for tilings in graphs},
Random Struct. Algorithms 64 (1) (2024) 94--124.

\bibitem{HellKirkpatrick1983}
D.G. Kirkpatrick, P. Hell,
\href{https://doi.org/10.1137/0212040}{On the complexity of general graph factor problems},
SIAM J. Comput. 12 (3) (1983) 601--609.

\bibitem{KnierimSu2021}
C. Knierim, P. Su,
\href{https://doi.org/10.1016/j.jctb.2020.12.006}{$K_r$-factors in graphs with low independence number},
J. Combin. Theory Ser. B 148 (2021) 60--83.

\bibitem{Komlos2000}
J. Koml\'os,
\href{https://doi.org/10.1007/s004930070020}{Tiling Tur\'an theorems},
Combinatorica 20 (2) (2000) 203--218.

\bibitem{KomlosSarkozySzemeredi1997}
J. Koml\'os, G.N. S\'ark\"ozy, E. Szemer\'edi,
\href{https://doi.org/10.1007/BF01196135}{Blow-up lemma},
Combinatorica 17 (1) (1997) 109--123.

\bibitem{KomlosSarkozySzemeredi2001}
J. Koml\'os, G.N. S\'ark\"ozy, E. Szemer\'edi,
\href{https://doi.org/10.1016/S0012-365X(00)00279-X}{Proof of the Alon--Yuster conjecture},
Discrete Math. 235 (1--3) (2001) 255--269.

\bibitem{KomlosSimonovits1996}
J. Koml\'os, M. Simonovits, Szemer\'edi's regularity lemma and its applications in graph theory,
in: D. Mikl\'os, V.T. S\'os, T. Sz\H{o}nyi (Eds.),
Combinatorics, Paul Erd\H{o}s is Eighty, Vol.~2, Bolyai Soc. Math. Stud., vol.~2,
J\'anos Bolyai Mathematical Society, Budapest, 1996, pp.~295--352.

\bibitem{KuhnOsthus2009'}
D. K\"uhn, D. Osthus,
\href{https://doi.org/10.1017/CBO9781107325975.007}{Embedding large subgraphs into dense graphs},
in: S. Huczynska, J.D. Mitchell, C.M. Roney-Dougal (Eds.), Surveys in Combinatorics 2009,
London Math. Soc. Lecture Note Ser., vol.~365,
Cambridge University Press, Cambridge, 2009, pp.~137--168.

\bibitem{KuhnOsthus2009}
D. K\"uhn, D. Osthus,
\href{https://doi.org/10.1007/s00493-009-2254-3}{The minimum degree threshold for perfect graph packings},
Combinatorica 29 (1) (2009) 65--107.

\bibitem{KuhnOsthusTreglown2009}
D. K\"uhn, D. Osthus, A. Treglown,
\href{https://doi.org/10.1137/080731256}{An Ore-type theorem for perfect packings in graphs},
SIAM J. Discrete Math. 23 (3) (2009) 1335--1355.

\bibitem{NenadovPehova2020}
R. Nenadov, Y. Pehova,
\href{https://doi.org/10.1137/18M1211970}{On a Ramsey--Tur\'an variant of the Hajnal--Szemer\'edi theorem},
SIAM J. Discrete Math. 34 (2) (2020) 1001--1010.

\bibitem{Szemeredi1978}
E. Szemer\'edi, Regular partitions of graphs,
in: J.-C. Bermond, J.-C. Fournier, M. Las Vergnas, D. Sotteau (Eds.),
Probl\`emes combinatoires et th\'eorie des graphes,
Colloq. Internat. CNRS, vol.~260, CNRS, Paris, 1978, pp.~399--401.

\bibitem{Turan1941}
P. Tur\'an, On an extremal problem in graph theory,
Mat. Fiz. Lapok 48 (1941) 436--452 (in Hungarian).

\end{thebibliography}
\end{document}